\documentclass[runningheads]{llncs}
\usepackage{algorithm}
\usepackage{algorithmic}
\usepackage{subcaption}
\usepackage{float}
\usepackage{graphicx}
\usepackage{xcolor}
\usepackage{hyperref}       
\usepackage{url}
\usepackage{ dsfont }

\usepackage{amsmath, amssymb}
\newcommand{\R}{\mathbb R}
\newcommand{\N}{\mathbb N}
\newcommand{\Z}{\mathbb Z}
\newcommand{\Pp}{\mathbb P}
\newcommand{\E}{\mathbb E}
\newcommand{\F}{\mathcal F}
\newcommand{\Law}{\operatorname{Law}}
\newcommand{\Var}{\operatorname{Var}}
\newcommand{\Beta}{\operatorname{Beta}}

\newcommand{\Exp}{\operatorname{Exp}}
\newcommand{\Gam}{\operatorname{Gamma}}
\newcommand{\TV}{\mathrm{TV}}
\newcommand{\one}{\mathbf 1}
\newcommand{\as}{\text{a.s.}}
\newcommand{\X}{\mathbf X}
\newcommand{\Y}{\mathbf Y}
\newcommand{\ZZ}{\mathbf Z}

\begin{document}
\title{Limit laws for Beta-Bernoulli Multi-armed Bandits with Thompson Sampling}
\titlerunning{Limit laws for Beta-Bernoulli Multi-arm Bandits with Thompson Sampling}
%
\author{Vladimir Yankovskiy\orcidID{0000-0002-6013-6319}}
\institute{\email{vladimir.vank0vskiy@yandex.com}}
\authorrunning{V. Yankovskiy}

%
%
\maketitle              
\begin{abstract}
In this paper we investigate the asymptotic behaviour of the conditional
error probability of Thompson sampling in stochastic
multi-armed Bernoulli bandits with independent beta priors
and a unique optimal arm and establish that
the normalized conditional error probability converges
in distribution if and only if the logarithmic jump
distribution associated with each suboptimal arm is
non-arithmetic. In the arithmetic case, we establish
phase-dependent limiting distributions. We also show
that the contributions of distinct suboptimal arms are
independent in every subsequential limiting distribution.

\end{abstract}
\section{Introduction}

\begin{definition}[Bandit model and Thompson sampling]\label{def:model}
Let $K\geq2$ be fixed. For each arm $i\in\{1,\ldots,K\}$ let
$(Y_{i,n})_{n\geq1}$ be an i.i.d. sequence of $Bern(p_i)$ random
variables, with the $K$ sequences mutually independent. Assume
that arm $1$ is the unique optimal arm and
\[
0<p_i<p_1=b<1,\qquad i=2,\ldots,K.
\]
The initial priors are independent, with distributions
$Beta(\alpha_i,\beta_i)$, $\alpha_i,\beta_i>0$.
Let $A_t$ be the arm selected at round $t$, let $F_t$ be the history of
actions and observed rewards through round $t$, and let
\[
N_i(t)=\sum_{s=1}^t \mathbb{I}_{\{A_s=i\}},\qquad
S_i(t)=\sum_{n=1}^{N_i(t)}Y_{i,n}.
\]
At round $t$, Thompson sampling draws conditionally independent samples
\[
\Theta_{i,t}\mid F_{t-1}\sim
Beta(\alpha_i+S_i(t-1),\beta_i+N_i(t-1)-S_i(t-1))
\]
using fresh randomization independent of the reward sequences, and
selects $A_t=\arg\max_i\Theta_{i,t}$. Ties have probability zero.
All probabilities throughout refer to the fixed true parameters
$(p_i)_{i=1}^K$.
\end{definition}

The asymptotic theory of stochastic multi-armed bandits
originates in the work of Thompson \cite{Thompson1933}
and Lai and Robbins \cite{LaiRobbins1985}.
The latter established a fundamental lower bound on the
expected number of selections of each suboptimal arm.
Agrawal and Goyal \cite{AgrawalGoyal2012} proved logarithmic
expected regret bounds for Thompson sampling.
Subsequently, Kaufmann, Korda and Munos
\cite{KaufmannKordaMunos2012} established its asymptotic
optimality for Bernoulli bandits.
This result was extended to one-dimensional exponential
family bandits by Korda, Kaufmann and Munos
\cite{KordaKaufmannMunos2013}.
These contributions primarily concern the asymptotic
behaviour of expected cumulative regret.

Kalkanli and Ozgur \cite{KalkanliOzgur2020} investigated
the convergence of conditional arm-selection probabilities.
Under the assumption of sublinear Bayesian regret,
they established the strong consistency of Thompson
sampling as an estimator of the optimal action.
In their subsequent studies of batched multi-armed bandits
\cite{KalkanliOzgur2021,KalkanliOzgur2023}, they obtained
results concerning the logarithmic decay of conditional
selection probabilities and its relationship to the
cumulative allocation effort.

Fan and Glynn \cite{FanGlynn2022} investigated the
distributional properties of cumulative regret beyond
its expectation.
For algorithms designed for Gaussian rewards, they
established strong laws of large numbers and central
limit theorems for Thompson sampling and upper confidence
bound algorithms in the fixed-gap regime.
In particular, they showed that the fluctuations of
suboptimal arm-selection counts occur on the scale
$\sqrt{\log T}$ and are asymptotically independent
across distinct suboptimal arms.

A complementary direction concerns process-level
approximations of bandit algorithms.
Fan and Glynn \cite{FanGlynn2021} established diffusion
approximations for Thompson sampling in the small-gap
regime, characterizing its limiting dynamics through
stochastic differential equations and stochastic
ordinary differential equations.
More recently, Han \cite{Han2026} developed a precise
asymptotic analysis of arm-selection dynamics for
Gaussian Thompson sampling-type algorithms, obtaining
deterministic limits for suitably normalized suboptimal
arm-selection counts and non-degenerate distributional
limits in settings with multiple optimal arms.

In contrast to these approaches, this paper
focuses on the instantaneous conditional probability
of selecting a suboptimal arm in the fixed-gap
Bernoulli bandit setting.
We investigate the normalized conditional error
probability
\[
    t(1-q_t),
    \qquad
    q_t=
    \mathbb{P}(A_t=i_*\mid\mathcal{F}_{t-1}),
\]
rather than cumulative regret or allocation counts.
We characterize its asymptotic dynamics by means of
piecewise-deterministic Markov processes in logarithmic
time and establish a classification of its limiting
behaviour based on the arithmetic properties of the
associated logarithmic jump distributions.

\begin{definition}[Conditional errors and multipliers]\label{def:errors}
Set
\[
r_{i,t}=\Pp(A_t=i\mid\F_{t-1}),\qquad q_t=r_{1,t},
\qquad Z_{i,t}=t r_{i,t}\quad(i\geq2),
\]
and write $\ZZ_t=(Z_{2,t},\ldots,Z_{K,t})$ and
$Z_t=t(1-q_t)=\sum_{i=2}^K Z_{i,t}$.
For $u,v\in(0,1)$ define the Bernoulli relative entropy
\[
D(u\Vert v)=u\log\frac uv+(1-u)\log\frac{1-u}{1-v}.
\]
For $i\geq2$, put
\[
d_i=D(p_i\Vert b),\qquad
a_{i,+}=\frac b{p_i},\qquad a_{i,-}=\frac{1-b}{1-p_i}.
\]
The multiplier $M_i$ takes the values $a_{i,+}>1$ and
$0<a_{i,-}<1$ with probabilities $p_i$ and $1-p_i$, respectively.
Thus $d_i>0$, $\E M_i=1$, and $\E\log M_i=-d_i$.
An arm is arithmetic if
\[
\rho_i=\frac{\log(b/p_i)}{\log((1-p_i)/(1-b))}\in\mathbb Q
\]
and nonarithmetic otherwise. Equivalently, the arithmetic condition
means $\log M_i\in h\Z$ almost surely for some $h>0$. For an
arithmetic arm let $h_i$ be the maximal such $h$, and set
$J=\{i\geq2:\rho_i\in\mathbb Q\}$.
\end{definition}

\begin{definition}[Limiting process and phases]\label{def:pdmp}
Let $\Y$ be the piecewise deterministic Markov process (PDMP) on
$(0,\infty)^{K-1}$ whose $i$th coordinate follows $\dot y_i=y_i$
between jumps, jumps at rate $y_i$, and is multiplied at each jump
by an independent copy of $M_i$. Conditional on the initial state,
the coordinate mechanisms are independent. Write $P_s$ and $P_s^{(i)}$
for the joint and coordinate transition semigroups.
For $z^{i,m}$ obtained by replacing $z_i$ by $mz_i$, the generator is
\[
\mathcal L f(z)=
\sum_{i=2}^K z_i\partial_i f(z)+
\sum_{i=2}^K z_i\E[f(z^{i,M_i})-f(z)].
\]
Define
\[
c_i=\log\left[
\frac{\sqrt{d_ip_i(1-p_i)}}{\sqrt{2\pi}(b-p_i)}
a_{i,+}^{\alpha_i}a_{i,-}^{\beta_i}\right],
\qquad
\ell(t)=\log t-\tfrac12\log\log t\quad(t>1).
\]
For $i\in J$, set $\theta_{i,t}=(\ell(t)+c_i)\bmod h_i$,
with phases interpreted in $\R/h_i\Z$. Define the compact phase space
\[
    \mathcal{T}
    =
    \overline{
        \left\{
            ((s+c_i)\bmod h_i)_{i\in J}
            :
            s\in\mathbb{R}
        \right\}
    }.
\]
If $J=\varnothing$, interpret $\mathcal T$ as a singleton.
\end{definition}

\begin{theorem}[Consistency and logarithmic-time process limit]
\label{thm:process-limit}
Under Definitions 1--3, the following assertions hold.

\begin{enumerate}
    \item Almost surely,
    \[
        q_t \longrightarrow 1,
        \qquad
        \frac{N_1(t)}{t} \longrightarrow 1,
    \]
    and
    \[
        \frac{N_i(t)}{\log t}
        \longrightarrow \frac{1}{d_i},
        \qquad i=2,\ldots,K.
    \]

    \item The laws of $\mathbf{Z}_t$ form a tight family
    in $(0,\infty)^{K-1}$. In particular,
    \[
        \lim_{L\to\infty}\limsup_{t\to\infty}
        \mathbb{P}\left(
            \min_{i\geq 2} Z_{i,t}<L^{-1}
            \ \text{or}\
            \max_{i\geq 2} Z_{i,t}>L
        \right)=0.
    \]

    \item The PDMP $\mathbf{Y}$ is nonexplosive.
    For any integer sequence $t_n\to\infty$ such that
    $\mathbf{Z}_{t_n}\Rightarrow\mu$, and every $H>0$,
    \[
        \left(
            \mathbf{Z}_{\lfloor t_ne^s\rfloor}
        \right)_{0\leq s\leq H}
        \Rightarrow
        \left(\mathbf{Y}(s)\right)_{0\leq s\leq H}
    \]
    in the space
    \[
        D([0,H],(0,\infty)^{K-1})
    \]
    endowed with the Skorokhod $J_1$ topology,
    where $\mathbf{Y}(0)\sim\mu$.
\end{enumerate}
\end{theorem}

\begin{theorem}[Invariant laws and mixing of the limiting process]
\label{thm:invariant-laws}
Under Definitions 1--3, the following assertions hold.

\begin{enumerate}
    \item For each $i\geq 2$, let $(E_{i,n})_{n\geq 0}$
    be i.i.d.\ $\operatorname{Exp}(1)$ random variables
    and let $(M_{i,n})_{n\geq 1}$ be i.i.d.\ copies
    of $M_i$, independent of the exponentials.

    The perpetuity
    \[
        W_i=
        \sum_{n=0}^{\infty}
        E_{i,n}\prod_{j=1}^{n}M_{i,j}
    \]
    is finite almost surely and satisfies
    \[
        \mathbb{E}[W_i^{-1}]=d_i.
    \]

    The $i$th coordinate of the PDMP admits an invariant
    probability measure $\pi_i$ characterized by
    \[
        \int_{(0,\infty)} f(z)\,\pi_i(dz)
        =
        \frac{1}{d_i}
        \mathbb{E}\left[\frac{f(W_i)}{W_i}\right]
    \]
    for every bounded measurable function
    $f:(0,\infty)\to\mathbb{R}$.

    \item If arm $i$ is nonarithmetic, then
    \[
        P_s^{(i)}(z,\cdot)\Rightarrow\pi_i
        \qquad\text{as }s\to\infty,
    \]
    uniformly over compact sets of initial states
    in a metric inducing weak convergence.

    \item If arm $i$ is arithmetic with maximal span
    $h_i$, then there exists a weakly continuous family
    \[
        (\pi_{i,\varphi})_{\varphi\in\mathbb{R}/h_i\mathbb{Z}}
    \]
    of probability measures satisfying
    \[
        \pi_{i,\varphi}
        \left(
            \{e^{\varphi+kh_i}:k\in\mathbb{Z}\}
        \right)=1,
    \]
    \[
        \pi_i=
        \frac{1}{h_i}\int_0^{h_i}
        \pi_{i,\varphi}\,d\varphi,
    \]
    and
    \[
        \pi_{i,\varphi}P_s^{(i)}
        =
        \pi_{i,(\varphi+s)\bmod h_i}.
    \]

    Moreover, for every compact set
    $C\subset(0,\infty)$,
    \[
        \lim_{s\to\infty}
        \sup_{z\in C}
        \left\|
            P_s^{(i)}(z,\cdot)
            -
            \pi_{i,(\log z+s)\bmod h_i}
        \right\|_{\mathrm{TV}}
        =0.
    \]
\end{enumerate}
\end{theorem}

\begin{theorem}[Joint distributional and arithmetic classification]
\label{thm:joint-classification}
Under Definitions 1--3, let $\pi_i$ and
$\pi_{i,\varphi}$ be the probability measures
introduced in Theorem~\ref{thm:invariant-laws}.

Let $(Q_i)_{i=2}^{K}$ be independent
$\operatorname{Gamma}(1/2,1)$ random variables,
where the second parameter denotes the rate.

For every arithmetic arm $i\in J$ and every
$\theta\in\mathbb{R}/h_i\mathbb{Z}$, define
\[
    \nu_{i,\theta}
    =
    \mathbb{E}\left[
        \pi_{i,(\theta-Q_i)\bmod h_i}
    \right].
\]
For every nonarithmetic arm $i\notin J$, set
$\nu_{i,\theta}=\pi_i$, ignoring the phase argument.

Then the following assertions hold.

\begin{enumerate}
    \item Along every integer sequence $t_n\to\infty$
    such that
    \[
        \theta_{i,t_n}\longrightarrow\theta_i
        \qquad\text{for all }i\in J,
    \]
    one has
    \[
        \mathbf{Z}_{t_n}
        \Rightarrow
        \bigotimes_{i=2}^{K}\nu_{i,\theta_i}.
    \]

    In particular, the coordinates of every
    subsequential limiting distribution of
    $\mathbf{Z}_t$ are independent.

    \item The set of all subsequential limiting
    distributions of $\mathbf{Z}_t$ is precisely
    \[
        \left\{
            \bigotimes_{i=2}^{K}\nu_{i,\theta_i}
            :
            \boldsymbol{\theta}\in\mathcal{T}
        \right\}.
    \]

    The parametrization
    \[
        \boldsymbol{\theta}
        \longmapsto
        \bigotimes_{i=2}^{K}\nu_{i,\theta_i}
    \]
    is continuous and injective, where the space
    of probability measures is endowed with the
    topology of weak convergence.

    If $J\neq\varnothing$, then $\mathcal{T}$
    is a translate of a connected subtorus of
    dimension
    \[
        \dim\mathcal{T}
        =
        \operatorname{rank}_{\mathbb{Q}}
        \{h_i^{-1}:i\in J\}.
    \]

    \item The vector $\mathbf{Z}_t$ converges
    in distribution if and only if
    $J=\varnothing$.

    In this case,
    \[
        \mathbf{Z}_t
        \Rightarrow
        \bigotimes_{i=2}^{K}\pi_i.
    \]
\end{enumerate}
\end{theorem}

\begin{theorem}[Weighted sums and conditional error probabilities]
\label{thm:weighted-sums}
Under Definitions 1--3, let $\pi_i$ and
$\nu_{i,\theta}$ be the probability measures
introduced in Theorems~\ref{thm:invariant-laws}
and~\ref{thm:joint-classification}, respectively.

The following assertions hold.

\begin{enumerate}
    \item For any fixed nonnegative weights
    $w_2,\ldots,w_K$, not all zero, define
    \[
        S_t^{(w)}
        =
        \sum_{i=2}^{K}w_iZ_{i,t}.
    \]

    The set of all subsequential limiting
    distributions of $S_t^{(w)}$ is
    \[
        \left\{
            \operatorname{Law}
            \left(
                \sum_{i=2}^{K}w_iX_{i,\theta_i}
            \right)
            :
            \boldsymbol{\theta}\in\mathcal{T}
        \right\},
    \]
    where, for each fixed
    $\boldsymbol{\theta}\in\mathcal{T}$,
    the random variables $X_{i,\theta_i}$ are
    independent and satisfy
    \[
        X_{i,\theta_i}\sim\nu_{i,\theta_i}.
    \]

    Moreover, $S_t^{(w)}$ converges in distribution
    if and only if every arm with $w_i>0$
    is nonarithmetic.

    If this condition holds, then
    \[
        S_t^{(w)}
        \Rightarrow
        \sum_{i:w_i>0}w_iZ_{i,\infty},
    \]
    where the random variables $Z_{i,\infty}$
    are independent and
    $Z_{i,\infty}\sim\pi_i$.

    Otherwise, $S_t^{(w)}$ has continuum many
    distinct subsequential limiting distributions.

    \item The normalized total conditional error
    \[
        Z_t=t(1-q_t)
    \]
    converges in distribution if and only if
    $J=\varnothing$.

    If $J=\varnothing$, then
    \[
        Z_t\Rightarrow
        \sum_{i=2}^{K}Z_{i,\infty},
    \]
    where the random variables $Z_{i,\infty}$
    are independent and
    $Z_{i,\infty}\sim\pi_i$.

    If $J\neq\varnothing$, then the set of all
    subsequential limiting distributions of $Z_t$
    is
    \[
        \left\{
            \mathop{*}_{i=2}^{K}\nu_{i,\theta_i}
            :
            \boldsymbol{\theta}\in\mathcal{T}
        \right\},
    \]
    and this set has the cardinality of the continuum.

    \item Let
    \[
        R_t
        =
        \mathbb{E}[b-p_{A_t}\mid\mathcal{F}_{t-1}]
        =
        \sum_{i=2}^{K}(b-p_i)r_{i,t}
    \]
    denote the conditional instantaneous pseudo-regret.

    Then $tR_t$ converges in distribution if and
    only if $J=\varnothing$.

    If $J=\varnothing$, then
    \[
        tR_t
        \Rightarrow
        \sum_{i=2}^{K}(b-p_i)Z_{i,\infty},
    \]
    where the random variables $Z_{i,\infty}$
    are independent and
    $Z_{i,\infty}\sim\pi_i$.

    If $J\neq\varnothing$, then $tR_t$ has
    continuum many distinct subsequential
    limiting distributions.
\end{enumerate}
\end{theorem}

\section{Preliminary results}

Before we begin the proof, let's recall several previous results, that we will be using.

\begin{theorem}[Lamperti representation; Section~1, equation~(1.2);
\cite{caballerochaumont}]
Let $(\xi_t)_{t\geq0}$ be a real-valued L\'evy
process starting from zero, and let $\alpha>0$.

Define
\[
A_t=\int_0^t\exp(\alpha\xi_s)\,ds
\]
and
\[
\tau(u)=\inf\{t\geq0:A_t>u\}.
\]

For every $x>0$, the process
\[
V_t^{(x)}
=
x\exp\left(\xi_{\tau(tx^{-\alpha})}\right)
\]
is a positive self-similar Markov process,
defined until its lifetime.

It satisfies the scaling relation
\[
\left(cV_{c^{-\alpha}t}^{(x)}\right)_{t\geq0}
\overset{d}{=}
\left(V_t^{(cx)}\right)_{t\geq0}
\]
for every $c>0$.

If $\xi_t\to+\infty$ almost surely as $t\to\infty$,
then the lifetime is infinite.
\end{theorem}

\begin{theorem}[Bertoin's invariant measure; Theorem~3.1(i)--(ii);
\cite{bertoin}]
Let $(\xi_t)_{t\geq0}$ be a real-valued L\'evy
process satisfying
\[
\mathbb E|\xi_1|<\infty,
\qquad
m:=\mathbb E\xi_1>0.
\]

Let $(V_t^{(x)})_{t\geq0}$ be the positive
self-similar Markov process of index one
associated with $\xi$ through the Lamperti
representation.

Define the exponential functional
\[
I=\int_0^\infty e^{-\xi_s}\,ds.
\]

Then
\[
I<\infty\qquad\text{almost surely}
\]
and
\[
\mathbb E[I^{-1}]=m.
\]

The Ornstein--Uhlenbeck type Markov process
\[
U_t^{(x)}=e^{-t}V_{e^t-1}^{(x)}
\]
admits an invariant probability measure
$\mu$ characterized by
\[
\int_{(0,\infty)}f(u)\,\mu(du)
=
\frac{1}{m}
\mathbb E\left[I^{-1}f(I^{-1})\right]
\]
for every bounded measurable function
$f:(0,\infty)\to\mathbb R$.

The corresponding stationary Markov process
is ergodic.
\end{theorem}

\begin{theorem}[Convergence of L\'evy overshoots; condition(H);
\cite{caballerochaumont}]
Let $(\xi_t)_{t\geq0}$ be a nonarithmetic
real-valued L\'evy process such that
\[
0<\mathbb E\xi_1
\leq \mathbb E|\xi_1|<\infty.
\]

For $z>0$, define
\[
T_z=\inf\{t\geq0:\xi_t\geq z\}.
\]

Then there exists a finite nonnegative random
variable $O_\infty$ such that
\[
\xi_{T_z}-z
\xrightarrow{d}O_\infty
\qquad\text{as }z\to+\infty.
\]
\end{theorem}

\begin{theorem}[Caballero--Chaumont convergence theorem;
Theorem 2; \cite{caballerochaumont}]
Let $(V_t^{(x)})_{t\geq0}$, $x>0$, be a family
of positive self-similar Markov processes
associated through the Lamperti representation
with a real-valued L\'evy process $\xi$.

Assume that
\[
\limsup_{t\to\infty}\xi_t=+\infty
\qquad\text{almost surely}.
\]

Let $\mathbb P_x$ denote the path law
of the process starting from $x>0$, and define
\[
T_z=\inf\{t\geq0:\xi_t\geq z\}.
\]

Then $\mathbb P_x$ converges weakly, as
$x\downarrow0$, to a nondegenerate probability
measure on the Skorokhod space if and only if
the following two conditions hold:

\begin{enumerate}
\item There exists a finite random variable
$O_\infty$ such that
\[
\xi_{T_z}-z\xrightarrow{d}O_\infty
\qquad\text{as }z\to+\infty.
\]

\item The logarithmic integrability condition
\[
\mathbb E\left[
\log^+\left(
\int_0^{T_1}e^{\xi_s}\,ds
\right)
\right]<\infty
\]
is satisfied.
\end{enumerate}

Under these conditions, the limiting law
$\mathbb P_0$ is the law of a positive
self-similar Markov process entering from zero.
\end{theorem}

\begin{theorem}[Entrance distribution; equation (2.9), Proposition~3;
\cite{caballerochaumont}]
Let $(V_t^{(x)})_{t\geq0}$ be a positive
self-similar Markov process of index one
associated with a L\'evy process $\xi$.

Suppose that the entrance process
$(V_t^{(0)})_{t\geq0}$ exists and that
\[
0<m:=\mathbb E\xi_1
\leq\mathbb E|\xi_1|<\infty.
\]

Set
\[
I=\int_0^\infty e^{-\xi_s}\,ds.
\]

Then for every $t>0$ and every nonnegative
measurable function $f$,
\[
\mathbb E_0[f(V_t)]
=
\frac{1}{m}
\mathbb E\left[
I^{-1}f\left(\frac{t}{I}\right)
\right].
\]
\end{theorem}

\begin{theorem}[Convergence to equilibrium; Theorem 1.8.3;
\cite{norris}]
Let $P$ be an irreducible and aperiodic
transition matrix on a finite or countable
state space $S$.

Assume that $P$ admits an invariant
probability distribution $\pi$.

Then, for any initial probability
distribution $\lambda$ on $S$,
\[
(\lambda P^n)(j)\longrightarrow\pi(j)
\]
for every $j\in S$ as $n\to\infty$.

In particular,
\[
P^n(i,j)\longrightarrow\pi(j)
\]
for all $i,j\in S$.

Consequently,
\[
\|\lambda P^n-\pi\|_{\mathrm{TV}}
\longrightarrow0.
\]
\end{theorem}

\begin{theorem}[Conditional Borel--Cantelli lemma; Theorem 4.3.4;
\cite{durrett}]
Let $(\mathcal F_n)_{n\geq0}$ be a filtration
and let $(A_n)_{n\geq1}$ be a sequence of events
satisfying $A_n\in\mathcal F_n$.

Then, up to an event of probability zero,
\[
\{A_n\text{ infinitely often}\}
=
\left\{
\sum_{n=1}^{\infty}
\mathbb P(A_n\mid\mathcal F_{n-1})
=\infty
\right\}.
\]

In particular, on the event
\[
\sum_{n=1}^{\infty}
\mathbb P(A_n\mid\mathcal F_{n-1})
<\infty,
\]
only finitely many of the events $A_n$ occur
almost surely.
\end{theorem}

\begin{proposition}[Random-index central limit theorem; Exercise 3.4.6; \cite{durrett}]
Let $(X_n)_{n\geq1}$ be an i.i.d. sequence
of real-valued random variables with
\[
\mathbb E X_1=0,
\qquad
\operatorname{Var}(X_1)=\sigma^2
\in(0,\infty).
\]

Define
\[
S_n=\sum_{k=1}^nX_k.
\]

Let $(a_n)_{n\geq1}$ be a deterministic
sequence of positive integers such that
$a_n\to\infty$, and let $(N_n)_{n\geq1}$
be nonnegative integer-valued random
variables satisfying
\[
\frac{N_n}{a_n}\xrightarrow{\mathbb P}1.
\]

Then
\[
\frac{S_{N_n}-S_{a_n}}
{\sqrt{a_n}}
\xrightarrow{\mathbb P}0,
\]
and consequently
\[
\frac{S_{N_n}}{\sigma\sqrt{a_n}}
\xrightarrow{d}\mathcal N(0,1).
\]

No independence between $N_n$ and
$(X_k)_{k\geq1}$ is required.
\end{proposition}

\begin{theorem}[Kronecker's theorem for a linear flow;
\cite{kronecker}]
Let
\[
\omega=(\omega_1,\ldots,\omega_m)\in\mathbb R^m,
\]
and define the torus
\[
\mathbb T^m=\mathbb R^m/\mathbb Z^m.
\]

Let
\[
H_\omega=
\overline{\{t\omega+\mathbb Z^m:t\in\mathbb R\}}
\subseteq\mathbb T^m.
\]

Then
\[
    H_\omega
    =
    \overline{
        \{t\omega+\mathbb{Z}^m:t\in\mathbb{R}\}
    }
    \subseteq\mathbb{T}^m.
\]

The set $H_\omega$ is a connected closed
subgroup of $\mathbb T^m$, and
\[
\dim H_\omega
=
\operatorname{rank}_{\mathbb Q}
\{\omega_1,\ldots,\omega_m\}.
\]

In particular,
\[
H_\omega=\mathbb T^m
\]
if and only if the frequencies
$\omega_1,\ldots,\omega_m$ are linearly
independent over $\mathbb Q$.
\end{theorem}

\section{Consistency, posterior tails and logarithmic allocation laws}\label{sec:proof-counts}

\begin{lemma}[Infinite sampling]\label{lem:infinite}
For every arm, $N_i(t)\to\infty$ almost surely.
\end{lemma}
\begin{proof}
Suppose an arm $i$ is selected only finitely often. On that event its
posterior eventually remains a fixed nondegenerate beta distribution.
Fix $x\in(b,1)$. By conditional independence,
\[
r_{i,t}\geq\Pp(\Theta_{i,t}>x\mid\F_{t-1})
\prod_{j\ne i}\Pp(\Theta_{j,t}<x\mid\F_{t-1}).
\]
Each infinitely sampled arm has empirical mean converging to $p_j$
by the strong law applied to its underlying reward sequence. Its
posterior mean consequently tends to $p_j$ and its posterior variance
tends to zero. Its posterior probability of being below $x$ thus tends
to one. Each finitely sampled arm has an eventually fixed beta
posterior assigning positive probability to both sides of $x$.
The displayed bound is eventually bounded away from zero by a
positive random constant, so $\sum_t r_{i,t}=\infty$ on the event
under consideration. The conditional Borel--Cantelli lemma
\cite[Theorem~4.3.4]{durrett} implies infinitely many selections there,
a contradiction.
\end{proof}

\begin{lemma}[Consistency]\label{lem:consistency}
Almost surely, $r_{i,t}\to0$ for $i\geq2$, $q_t\to1$, and
$N_1(t)/t\to1$.
\end{lemma}
\begin{proof}
By Lemma~\ref{lem:infinite} and the strong law, all posteriors
concentrate at the true parameters. The positive gaps then imply
$q_t\to1$. For each arm, $\one_{\{A_s=i\}}-r_{i,s}$ are bounded
martingale differences. The series of these differences divided by
$s$ converges almost surely by square-integrable martingale
convergence, since the expected squared increments are summable.
Kronecker's lemma gives
$t^{-1}\sum_{s\leq t}(\one_{\{A_s=i\}}-r_{i,s})\to0$ almost surely.
Taking the Cesaro average of $q_s\to1$ proves the count assertion.
\end{proof}

\begin{lemma}[Beta-tail asymptotics]\label{lem:beta}
For $B_n\sim\Beta(\alpha+nu,\beta+n(1-u))$ with fixed
$\alpha,\beta>0$,
\[
\Pp(B_n>x)=n^{-1/2}C_{\alpha,\beta}(u,x)
e^{-nD(u\Vert x)}(1+o(1)),
\]
uniformly on compact subsets of $\{(u,x):0<u<x<1\}$, where
\[
C_{\alpha,\beta}(u,x)=
\frac{\sqrt{u(1-u)}}{\sqrt{2\pi}(x-u)}
\left(\frac xu\right)^\alpha
\left(\frac{1-x}{1-u}\right)^\beta.
\]
The analogous lower-tail estimate follows by replacing $B_n$ by $1-B_n$.
\end{lemma}
\begin{proof}
Set $g(v)=v^{\alpha-1}(1-v)^{\beta-1}$ and
$L_u(v)=u\log v+(1-u)\log(1-v)$. The probability is the ratio of
$\int_x^1 e^{nL_u(v)}g(v)\,dv$ to $\int_0^1e^{nL_u(v)}g(v)\,dv$.
The latter integral has its unique maximum at $u$, where
$L_u''(u)=-1/[u(1-u)]$. Substituting $v=u+y/\sqrt n$,
Taylor expansion and Gaussian integration give
\[
\int_0^1e^{nL_u(v)}g(v)\,dv
=e^{nL_u(u)}g(u)\sqrt{\frac{2\pi u(1-u)}n}(1+o(1)).
\]
On $[x,1)$ the maximum is at $x$,
with $-L_u'(x)=(x-u)/[x(1-x)]$. Substituting $v=x+y/n$
and integrating the limiting exponential gives
\[
\int_x^1e^{nL_u(v)}g(v)\,dv
=\frac{e^{nL_u(x)}g(x)}{n|L_u'(x)|}(1+o(1)).
\]
For parameters in a fixed compact subset of $0<u<x<1$, the local
Taylor expansions are uniform; the curvature and endpoint slope
are bounded away from zero, and $g$ is bounded and continuous in
uniform neighborhoods of the maximizing points. Outside those
neighborhoods the log-likelihood has a uniform strictly positive
gap below the relevant maximum; integrability of $g$ controls the
remaining integrals, including near $0$ and $1$. This justifies
uniform dominated convergence in both substitutions. Divide the
expressions and use $L_u(u)-L_u(x)=D(u\Vert x)$.
\end{proof}

\begin{definition}[Posterior tail]
Set $R_{i,t}(x)=\Pp(\Theta_{i,t}>x\mid\F_{t-1})$ and
$C_i=C_{\alpha_i,\beta_i}$.
\end{definition}

\begin{lemma}[Preliminary logarithmic bound]\label{lem:upper}
For $i\geq2$, $N_i(t)=O(\log t)$ almost surely.
\end{lemma}
\begin{proof}
Fix $x\in(p_i,b)$. Selection of $i$ implies either
$\Theta_{i,t}>x$ or $\Theta_{1,t}\leq x$. By
Lemmas~\ref{lem:consistency} and \ref{lem:beta}, there exist deterministic
$c,c'>0$ such that eventually almost surely
\[
r_{i,t}\leq e^{-cN_i(t-1)}+e^{-c't}.
\]
Choose $C>2/c$. The conditional probabilities of selecting $i$ on
the predictable event $N_i(t-1)\geq C\log t$ are eventually bounded
by $t^{-2}+e^{-c't}$, so are summable almost surely.
Conditional Borel--Cantelli implies only finitely many selections
under this condition. Each subsequent selection increases the count
from a value below $C\log t$ by one, while the count remains constant
between selections. This proves the bound.
\end{proof}

\begin{lemma}[Asymptotically negligible competition]\label{lem:ratio}
For each $i\geq2$,
\[
r_{i,t}/R_{i,t}(b)\longrightarrow1\qquad\as
\]
\end{lemma}
\begin{proof}
Put $\delta_t=t^{-1/4}$. The Chernoff bound for the underlying
Bernoulli sequence of arm 1 gives
$\Pp(|n^{-1}\sum_{j=1}^nY_{1,j}-b|>n^{-1/3})
\leq2e^{-c n^{1/3}}$ for some $c>0$ (by bounding its centered
log-moment generating function by $C\lambda^2$ near zero).
Borel--Cantelli and Lemma~\ref{lem:consistency} show that the optimal
arm's empirical mean is within $o(\delta_t)$ of $b$. Therefore
\[
\varepsilon_t=\Pp(|\Theta_{1,t}-b|>\delta_t\mid\F_{t-1})
\leq e^{-c_0\sqrt t}
\]
eventually almost surely. Indeed, outside this interval, with $u$ the
empirical mean and $n=N_1(t-1)\sim t$, one has
$D(u\Vert v)\geq c_1\delta_t^2$, by the elementary bound
$D(u\Vert v)\geq2(u-v)^2$ obtained by differentiating in $u$.
The beta normalizer is bounded below by a constant times
$n^{-1/2}e^{nL_u(u)}$ as in Lemma~\ref{lem:beta}; the prior factor is
integrable. This gives the asserted exponential bound.

Conditional independence yields
\begin{align*}
r_{i,t}&\leq R_{i,t}(b-\delta_t)+\varepsilon_t,\\
r_{i,t}&\geq R_{i,t}(b+\delta_t)(1-\varepsilon_t)
\prod_{\substack{j\geq2\\j\ne i}}(1-R_{j,t}(b+\delta_t)).
\end{align*}
By Lemma~\ref{lem:upper}, $N_i(t-1)\delta_t\to0$. The uniform
asymptotics of Lemma~\ref{lem:beta} and differentiability of $D(u\Vert x)$
in $x$ on a suitable compact subset give
$R_{i,t}(b\pm\delta_t)/R_{i,t}(b)\to1$.
The same asymptotics and the logarithmic count bound imply an
eventual polynomial lower bound on $R_{i,t}(b)$, so
$\varepsilon_t/R_{i,t}(b)\to0$. All other suboptimal tails tend to zero
by posterior concentration. Divide both bounds by $R_{i,t}(b)$.
\end{proof}

\begin{lemma}[Exact logarithmic law of large numbers]\label{lem:counts}
For each $i\geq2$, $N_i(t)/\log t\to1/d_i$ almost surely.
\end{lemma}
\begin{proof}
Lemmas~\ref{lem:beta} and \ref{lem:ratio} and the strong law imply
$-\log r_{i,t}/N_i(t-1)\to d_i$ almost surely.
Let $T_n$ be the round of the $n$th selection of arm $i$, and
$G_n=T_{n+1}-T_n$. All $T_n$ are finite almost surely.
Fix $0<\epsilon<d_i/2$ and set $l_n=e^{-(d_i+\epsilon)n}$,
$u_n=e^{-(d_i-\epsilon)n}$. Eventually almost surely, throughout
each waiting interval after the $n$th pull up to and including the
next selection, $l_n\leq r_{i,t}\leq u_n$.

To avoid conditioning on a future event, stop each waiting interval
at the first preselection violation of this bound. Iterated
conditioning from the stopping time $T_n$ gives
\begin{align*}
\Pp(G_n>m,\ \text{no violation in the first }m\text{ steps})
&\leq(1-l_n)^m,\\
\Pp(G_n\leq m,\ \text{no violation before or at selection})
&\leq mu_n.
\end{align*}
The first estimate comes from multiplying conditional upper bounds
for continued waiting on good states, and the second from summing
conditional selection probabilities up to violation or selection.
Take $m=\lceil e^{(d_i+2\epsilon)n}\rceil$ in the first bound and
$m=\lfloor e^{(d_i-2\epsilon)n}\rfloor$ in the second. The resulting
bounds are summable in $n$. Almost surely, violations do not occur
for sufficiently large $n$. Borel--Cantelli and then a countable
sequence $\epsilon\downarrow0$ give $\log G_n/n\to d_i$.
The identity $T_n=T_1+\sum_{k=1}^{n-1}G_k$ gives
$\log T_n/n\to d_i$ (use the last summand and a geometric upper
bound). Inverting the increasing sequence proves the assertion.
\end{proof}

\section{Posterior multipliers and tightness}\label{sec:proof-tightness}

\begin{definition}[Auxiliary process and posterior multipliers]
Set $X_{i,t}=tR_{i,t}(b)$ and $\X_t=(X_{2,t},\ldots,X_{K,t})$.
Let $B_{i,t,+}$ and $B_{i,t,-}$ be the ratios of the updated
posterior tail at $b$ to the old tail, after success and failure.
By Lemma~\ref{lem:ratio},
\begin{equation}\label{eq:equiv}
Z_{i,t}/X_{i,t}\to1\qquad\as
\end{equation}
\end{definition}

\begin{lemma}[Limits of posterior multipliers]\label{lem:mult}
Almost surely, $B_{i,t,+}\to a_{i,+}$ and $B_{i,t,-}\to a_{i,-}$.
\end{lemma}
\begin{proof}
For $\Theta$ distributed according to the current posterior,
updating on success multiplies its density by $\Theta/\E\Theta$, so
\[
B_{i,t,+}=\frac{\E[\Theta\mid\Theta>b]}{\E\Theta},\qquad
B_{i,t,-}=\frac{\E[1-\Theta\mid\Theta>b]}{\E[1-\Theta]}.
\]
The posterior mean tends to $p_i$. For any $0<\delta<1-b$,
Lemma~\ref{lem:beta} gives
$\Pp(\Theta>b+\delta)/\Pp(\Theta>b)\to0$, since
$D(p_i\Vert b+\delta)>D(p_i\Vert b)$. Thus the conditional law
given $\Theta>b$ concentrates at $b$ and its mean tends to $b$.
Substitution proves both limits.
\end{proof}

\begin{lemma}[Exact one-step moment identity]\label{lem:moment}
For $v\in\R$ put
$m_{i,t}(v)=p_iB_{i,t,+}^{v}+(1-p_i)B_{i,t,-}^{v}$.
Then
\begin{equation}\label{eq:moment}
\E[X_{i,t+1}^{v}\mid\F_{t-1}]
=X_{i,t}^{v}(1+1/t)^{v}\{1+r_{i,t}[m_{i,t}(v)-1]\},
\end{equation}
and $m_{i,t}(v)\to\E M_i^v$ almost surely.
\end{lemma}
\begin{proof}
When arm $i$ is not selected, the tail does not change and $X_{i,t}$
is multiplied by $1+1/t$. Upon selection it additionally acquires
the success or failure multiplier. The next reward has conditional
success probability $p_i$ given the history and selection of arm $i$.
Taking conditional expectations gives the identity; the limit is
Lemma~\ref{lem:mult}.
\end{proof}

\begin{lemma}[Localized Lyapunov drift]\label{lem:drift}
There exist $0<\gamma<1$, $\eta>0$, $C,c>0$ and events
$G_t\in\F_{t-1}$ such that $G_t$ holds for all sufficiently large $t$
almost surely and, on $G_t$,
\[
\E[V(\X_{t+1})\mid\F_{t-1}]
\leq V(\X_t)+\frac{C-cV(\X_t)}t,\qquad
V(x)=\sum_{i=2}^K(x_i^\gamma+x_i^{-\eta}).
\]
\end{lemma}
\begin{proof}
Fix $0<\gamma<1$ and $\eta>0$. Strict concavity and
$\E M_i=1$ give $\E M_i^\gamma<1$. Since there are finitely many
arms, Lemmas~\ref{lem:ratio} and \ref{lem:mult} give deterministic
constants $\kappa>0,C_\eta<\infty$ and events, eventually satisfied
almost surely, on which
\[
m_{i,t}(\gamma)\leq1-\kappa,\qquad
\tfrac12 X_{i,t}/t\leq r_{i,t}\leq2X_{i,t}/t,\qquad
m_{i,t}(-\eta)\leq C_\eta.
\]
Require additionally that all posterior multipliers are uniformly
bounded above and away from zero. These conditions are predictable.
From \eqref{eq:moment}, for deterministic positive constants,
\begin{align*}
\E[X_{i,t+1}^\gamma-X_{i,t}^\gamma\mid\F_{t-1}]
&\leq t^{-1}(C_1X_{i,t}^\gamma-c_1X_{i,t}^{\gamma+1}),\\
\E[X_{i,t+1}^{-\eta}-X_{i,t}^{-\eta}\mid\F_{t-1}]
&\leq t^{-1}(-c_2X_{i,t}^{-\eta}+C_2X_{i,t}^{1-\eta}).
\end{align*}
Indeed $(1+1/t)^\gamma-1=O(1/t)$ and
$(1+1/t)^{-\eta}-1\leq-c_2/t$ for sufficiently large $t$.
The term $-c_1x^{\gamma+1}$ dominates at infinity and
$-c_2x^{-\eta}$ at zero. By continuity on the remaining compact
interval the sum of the bracketed expressions is at most
$C_3-c_3(x^\gamma+x^{-\eta})$. Sum over the arms and include
a deterministic lower bound on $t$ in $G_t$.
\end{proof}

\begin{lemma}[Tightness away from both boundaries]\label{lem:tight}
The laws of $\X_t$ and $\ZZ_t$ are tight on $(0,\infty)^{K-1}$.
\end{lemma}
\begin{proof}
Fix a sufficiently large deterministic $T$. Put
\[
\tau_T=\inf\{t\geq T:G_t^c\},\qquad
v_t=\E[V(\X_t)\one_{\{\tau_T\geq t\}}].
\]
Then $\Pp(\tau_T<\infty)\to0$ as $T\to\infty$. Since
$\{\tau_T>t\}\in\F_{t-1}$, Lemma~\ref{lem:drift} gives
\[
v_{t+1}\leq(1-c/t)v_t+C/t
\]
for $t\geq T>c$. The initial expectation is finite because there
are finitely many posterior counts at fixed time. Iteration gives
$\limsup_{t\to\infty}v_t\leq C/c$. Therefore
\[
\limsup_{t\to\infty}\Pp(V(\X_t)>L)
\leq\Pp(\tau_T<\infty)+C/(cL).
\]
Let first $L\to\infty$ and then $T\to\infty$. Sublevel sets of $V$
are compact in the positive orthant. Equation \eqref{eq:equiv}
transfers tightness to $\ZZ_t$; finitely many initial times do not
affect the conclusion.
\end{proof}

\begin{lemma}[Compact containment on logarithmic windows]\label{lem:contain}
For every $H>0$,
\[
\lim_{L\to\infty}\limsup_{T\to\infty}
\Pp\left(\exists t\in[T,\lfloor Te^H\rfloor]:
\X_t\notin[L^{-1},L]^{K-1}\right)=0.
\]
\end{lemma}
\begin{proof}
On good states, \eqref{eq:moment} gives
$\E[X_{i,t+1}^\gamma\mid\F_{t-1}]
\leq(1+1/t)^\gamma X_{i,t}^\gamma$.
Hence $(t\wedge\tau_T)^{-\gamma}X_{i,t\wedge\tau_T}^\gamma$ is
a nonnegative supermartingale in the preselection filtration.
On the event $X_{i,T}\leq B$, its maximal inequality bounds the
probability of reaching $L$ by time $Te^H$ before $\tau_T$ by
$e^{\gamma H}B^\gamma/L^\gamma$. Lemma~\ref{lem:tight} controls
the initial state and the probability of $\tau_T<\infty$ vanishes.

Stop additionally at the first time any coordinate exceeds $L$.
Before either stop, the sum of conditional probabilities of selecting
a suboptimal arm is at most $2(K-1)L/t$. The expected number of
suboptimal selections before the stops and on the window is at most
$2(K-1)L(H+o(1))$. Thus for fixed upper bound $L$ their number is tight.
On good states the multipliers are bounded below by a constant
$a\in(0,1]$, and between updates coordinates increase.
If initial coordinates are at least $B^{-1}$ and there are at most
$J_0$ updates, they remain at least $B^{-1}a^{J_0}$. Taking
successively an initial compact, an upper bound, a bound on the number
of updates, and finally a lower bound proves the claim.
\end{proof}

\section{The local process limit in logarithmic time}\label{sec:proof-local}

\begin{lemma}[Nonexplosion and continuity of the PDMP]\label{lem:feller}
The PDMP is nonexplosive. Its transition laws are weakly continuous
in the initial state and time, and on finite windows it satisfies
compact containment uniformly over compact sets of initial states.
\end{lemma}
\begin{proof}
A coordinate at state $y>0$ has next jump time
$\log(1+E/y)$ with $E\sim\Exp(1)$, because its integrated hazard
before that time is $y(e^s-1)$; the postjump value is $M_i(y+E)$.
These formulas give a sequential construction.
Writing $F(z)=\sum_{i=2}^Kz_i$, the generator satisfies
$\mathcal LF(z)=F(z)$ since $\E M_i=1$. Localized at upper levels,
$e^{-s}F(\Y(s))$ is a nonnegative local martingale; its maximal
inequality gives
\[
\Pp_z\left(\sup_{0\leq s\leq H}F(\Y(s))\geq L\right)
\leq e^H F(z)/L
\]
for the process constructed up to explosion. Bounded $F$ bounds the
total jump intensity. Infinitely many jumps in finite time therefore
require leaving every upper level, an event excluded by the estimate.
On an upper-bounded region the number of jumps is dominated by a
Poisson count at the corresponding bounded rate. The positive lower
bounds on multipliers and increasing flow give compact containment
away from zero for compact initial states.

Use common exponentials and common marks in the construction for
nearby initial values. Each finite list of jump times and postjump
values depends continuously on the initial value. Jump times are
conditionally continuously distributed so fixed deterministic times
are almost surely not jump times, and distinct coordinates almost
surely do not jump simultaneously. Nonexplosion and compact
containment reduce bounded windows to finitely many jumps with
arbitrarily high probability. This gives weak continuity of the
transition laws and, by aligning corresponding jump times, weak
continuity of path laws in the $J_1$ topology on each finite window.
\end{proof}

\begin{lemma}[Logarithmic-window process limit]\label{lem:local}
If $T_n\to\infty$ and $\X_{T_n}\Rightarrow\mu$, then for each $H>0$
the laws of $(\X_{\lfloor T_ne^s\rfloor})_{0\leq s\leq H}$ converge
to the PDMP path law with initial distribution $\mu$ in the $J_1$
topology. The analogous assertion holds for $\ZZ$.
\end{lemma}
\begin{proof}
Write $T=T_n$, $s_t=\log(t/T)$ and construct a PDMP starting at $\X_T$.
From bounded state $y$ at $s_t$, over the interval of length
$\Delta s_t=\log(1+1/t)$ the probabilities of exactly one marked
jump in coordinate $i$ with sign $+$ or $-$ are
$p_i y_i/t+O(t^{-2})$ and $(1-p_i)y_i/t+O(t^{-2})$, respectively.
The probability of at least two jumps is $O(t^{-2})$.
These estimates are uniform on compacts: the flow before the first
jump is explicit, and the rate before and immediately after the first
jump is uniformly bounded on short intervals, which bounds the
two-jump probability and permits integration of the first-event hazard.
The TS categorical probabilities are $p_i r_{i,t}$ and $(1-p_i)r_{i,t}$,
with the remaining category representing no suboptimal update.

By Lemmas~\ref{lem:ratio} and \ref{lem:mult} there exists
deterministic $\epsilon_T\downarrow0$ such that with probability
tending to one, for all $t\geq T$ and all suboptimal arms,
\[
|r_{i,t}/R_{i,t}(b)-1|\leq\epsilon_T,\qquad
|B_{i,t,\pm}-a_{i,\pm}|\leq\epsilon_T.
\]
Use these conditions predictably: stop at the first violation,
exit from a fixed compact, or after $J_0$ marked jumps.
At each step maximally couple the conditional categorical laws of
the two processes, treating multiple PDMP jumps as a separate
category. Then generate the PDMP segment conditional on its category
and the TS history conditional on its category, preserving both
original marginal conditional laws.

When events agree, the TS endpoint updates the marked coordinate by
$(1+1/t)x_i B_{i,t,\pm}$ and the PDMP endpoint by
$(1+1/t)y_i a_{i,\pm}$, independently of the time of its jump inside
the interval, since flow and multiplication commute. Unmarked
coordinates acquire the same deterministic growth. With at most
$J_0$ matched jumps before the stops, the grid discrepancy is at most
$C_{H,J_0,L}\epsilon_T$. Thus the next conditional categorical total
variation distance is $O(\epsilon_T/t+t^{-2})$. The probability
of a mismatch before the stops is bounded by
\[
C\sum_{t=T}^{\lfloor Te^H\rfloor}
(\epsilon_T/t+t^{-2})\longrightarrow0.
\]
By Lemmas~\ref{lem:contain} and \ref{lem:feller}, both paths stay in
a suitable compact with probability arbitrarily close to one.
Before upper-level exit the number of updates is tight by the bounded
rates and the sum of TS conditional probabilities. Violations of
the multiplier and tail conditions also have vanishing probability.
Thus the stops can be removed.

On matched paths, the corresponding jump times differ by at most the
maximum grid step, tending to zero. With boundedly many jumps, a
piecewise linear increasing homeomorphism of the time interval
aligns them; the flow approximation and discrepancies at grid
points tend to zero in the $J_1$ metric. Exclude a jump in the final
grid interval adjoining $H$ at a probability cost $O(1/T)$ on
localized states (also when its endpoint is exactly $H$).
By Lemma~\ref{lem:feller}, weak convergence of the initial states
implies weak convergence of the associated PDMP path laws.
Finally, \eqref{eq:equiv} holds uniformly over all sufficiently late
times almost surely, in the sense that the supremum of the ratio
errors for $t\geq T$ tends to zero. With compact containment this
makes the trajectory discrepancy of $\X$ and $\ZZ$ vanish in
probability uniformly on the window, proving the last assertion.
\end{proof}

\section{Lamperti representation, invariant laws and nonarithmetic mixing}\label{sec:proof-nonarithmetic}

\begin{lemma}[Lamperti representation]\label{lem:lamperti}
Suppress the arm index and let $Y$ be the coordinate PDMP starting
at $z>0$, with multiplier $M$ and $d=-\E\log M>0$.
Let
\[
\xi(u)=-\sum_{j=1}^{P(u)}\log M_j,
\]
where $P$ is an independent rate-one Poisson process and the $M_j$
are independent copies of $M$. Define the index-one positive
self-similar Markov process
\[
V_u^{(x)}=x\exp(\xi_{\tau(u/x)}),\qquad
\tau(v)=\inf\left\{r\geq0:\int_0^r e^{\xi(a)}\,da>v\right\}.
\]
Then, as processes,
\[
(Y(s)^{-1})_{s\geq0}
\overset{d}{=}(e^{-s}V_{e^s-1}^{(1/z)})_{s\geq0}.
\]
\end{lemma}
\begin{proof}
The process $\xi$ has mean $\E\xi(1)=d>0$ and is a compound Poisson
Levy process. Its Lamperti time change is the representation above
\cite[Section~1, equation~(1.2)]{caballerochaumont}. In physical
time the process $V$ is constant between jumps, which multiply its
value by $M^{-1}$ at rate inversely proportional to its current
value. After the transformation $U(s)=e^{-s}V(e^s-1)$ the flow
becomes $\dot U=-U$ and the jump rate becomes $1/U$. The reciprocal
of $Y$ has exactly these characteristics: its jump multiplies
by $M^{-1}$ and the rate is $Y=1/U$. Both start at $1/z$.
Equality of the explicit sequential constructions proves the
assertion.
\end{proof}

\begin{lemma}[Invariant law]\label{lem:invariant}
For a coordinate with multiplier $M$, the perpetuity
\[
W=\sum_{n=0}^{\infty}E_n\prod_{j=1}^nM_j
\]
converges almost surely, $\E W^{-1}=d$, and the measure
\[
\pi(f)=\frac1d\E[W^{-1}f(W)]
\]
is invariant for the coordinate PDMP.
\end{lemma}
\begin{proof}
The strong law gives
$n^{-1}\log\prod_{j=1}^n M_j\to-d<0$ almost surely. The
exponentials $E_n$ grow subexponentially almost surely by
Borel--Cantelli, so the series converges. Decomposition into the
holding intervals of the compound Poisson process of
Lemma~\ref{lem:lamperti} gives
\[
\int_0^\infty e^{-\xi(s)}\,ds\overset{d}{=}W.
\]
Since $\xi$ has integrable jumps and $\E\xi(1)=d>0$, the
hypotheses of Bertoin \cite[Theorem~3.1(i)--(ii)]{bertoin} are
satisfied. That theorem gives an invariant finite measure for
the Ornstein--Uhlenbeck type process $e^{-s}V(e^s-1)$, namely
$f\mapsto\E[W^{-1}f(W^{-1})]$, whose mass is $d$. Hence
$\E W^{-1}=d$. Normalize the measure and apply the reciprocal
map using Lemma~\ref{lem:lamperti} to obtain $\pi$.
\end{proof}

\begin{lemma}[Nonarithmetic mixing]\label{lem:nonarith}
If the multiplier is nonarithmetic, then
$P_s(z,\cdot)\Rightarrow\pi$ as $s\to\infty$, uniformly over
compact sets of initial states.
\end{lemma}
\begin{proof}
The Levy process $\xi$ is nonarithmetic in this case and satisfies
$0<\E\xi(1)\leq\E|\xi(1)|<\infty$. This verifies condition (H) in
\cite{caballerochaumont}. To apply their Theorem~2, also check
\[
\E\log^+\left(\int_0^{T_1}e^{\xi(s)}\,ds\right)<\infty,
\]
where $T_1$ is the first passage time across level $1$.
Before $T_1$ the integrand is at most $e$, so it suffices that
$\E T_1<\infty$. The embedded random walk with increments
$J_k=-\log M_k$ has bounded increments and mean $d>0$.
For sufficiently small $\lambda>0$,
$\varrho=\E e^{-\lambda J_1}<1$. If $\sigma$ is the first
index for which $S_n=\sum_{k=1}^nJ_k>1$, then
\[
\Pp(\sigma>n)\leq\Pp(S_n\leq1)\leq e^\lambda\varrho^n.
\]
Thus $\E\sigma<\infty$, and independent rate-one Poisson holding
times give $\E T_1<\infty$ (the strict-crossing time also bounds
a weak-crossing time).

Caballero and Chaumont \cite[Theorem~2]{caballerochaumont} now give
weak path convergence of $V^{(x)}$ to the entrance process $V^{(0)}$
as $x\downarrow0$. In particular,
$V_1^{(x)}\Rightarrow V_1^{(0)}$; the entrance process has no jump
at a fixed positive time, as follows from its Markov property and
the conditional holding-time construction from any earlier positive
time. By self-similarity and Lemma~\ref{lem:lamperti},
\[
Y(s)\overset{d}{=}
\left[(1-e^{-s})V_1^{(1/[z(e^s-1)])}\right]^{-1}.
\]
The entrance law \cite[equation~(2.9)]{caballerochaumont} gives
$\E f((V_1^{(0)})^{-1})=d^{-1}\E[W^{-1}f(W)]$.
The entrance value is strictly positive and finite, so the displayed
representation proves convergence to $\pi$.
For a compact set $C\subset(0,\infty)$,
$\sup_{z\in C}1/[z(e^s-1)]\to0$.
If uniform weak convergence failed, one could choose $s_n\to\infty$
and $z_n\in C$ violating it, but the same entrance-law argument would
give convergence for those initial values, a contradiction.
\end{proof}

\section{Arithmetic phase laws and mixing within phases}\label{sec:proof-arithmetic}

\begin{definition}[Arithmetic phase classes]
For an arithmetic coordinate with maximal span $h$, set
$S_\phi=\{e^{\phi+kh}:k\in\Z\}$ for $\phi\in\R/h\Z$.
\end{definition}

\begin{lemma}[Phase rotation and irreducibility]\label{lem:phasechain}
For the arithmetic PDMP,
\[
\log Y(s)\bmod h=(\log Y(0)+s)\bmod h.
\]
On each $S_\phi$, the $h$-skeleton with transition kernel $P_h$
is an irreducible aperiodic countable-state Markov chain.
\end{lemma}
\begin{proof}
Between jumps the logarithm has unit derivative, and every jump
adds an element of $h\Z$. Hence the phase rotates deterministically.
Write $\log a_+=mh$ and $\log a_-=-nh$ for relatively prime
positive integers $m,n$ (maximality of $h$).
Over time $h$ the change of the lattice index equals
$1+mu-nv$, where $u,v$ count jumps of the two signs.
Every integer $k$ has this form with $u,v$ nonnegative integers:
use Bezout's identity and add suitable multiples of $(n,m)$
to make both coordinates nonnegative.
Any fixed finite ordered list of those jumps in an interval of
length $h$, with no further jumps, has positive probability.
Indeed, the conditional waiting times have strictly positive
densities on $(0,\infty)$, the two marks have positive probabilities,
and after any fixed finite list the probability of surviving to the
end of the interval is positive. Thus every transition in one
skeleton step, including a self-transition, has positive probability.
\end{proof}

\begin{lemma}[Invariant phase laws]\label{lem:phaselaws}
There exists a weakly continuous family
$(\pi_\phi)_{\phi\in\R/h\Z}$ of measures supported on $S_\phi$,
such that
\[
\pi=\frac1h\int_0^h\pi_\phi\,d\phi,\qquad
\pi_\phi P_s=\pi_{(\phi+s)\bmod h}.
\]
Each $\pi_\phi$ is the unique invariant probability measure of the
corresponding $h$-skeleton.
\end{lemma}
\begin{proof}
By invariance of $\pi$ and deterministic phase rotation, the
projection of $\pi$ onto the phase circle is invariant under
all rotations. It is therefore normalized Haar (Lebesgue) measure.
Disintegrate $\pi$ as $h^{-1}\int_0^h\widehat\pi_\phi\,d\phi$,
where $\widehat\pi_\phi$ is supported on $S_\phi$ for almost every
$\phi$. Invariance under $P_h$, which preserves each phase class,
implies $\widehat\pi_\phi P_h=\widehat\pi_\phi$ almost everywhere:
apply uniqueness of disintegration, or a countable
determining class of functions. Choose one such phase $\phi_0$.
For any $\phi$ set
\[
\pi_\phi=\widehat\pi_{\phi_0}P_{(\phi-\phi_0)\bmod h}.
\]
The semigroup property and $\widehat\pi_{\phi_0}P_h=
\widehat\pi_{\phi_0}$ imply the covariance under $P_s$,
including across a wrap of the phase. Weak continuity follows
from stochastic continuity of the process, also at the wrap because
the two endpoint measures coincide. The phase support is given by
Lemma~\ref{lem:phasechain}. By irreducibility of the countable skeleton,
an invariant probability is unique \cite[Chapter~1]{norris}.
Consequently $\pi_\phi=\widehat\pi_\phi$ almost everywhere,
which proves the integral identity.
\end{proof}

\begin{lemma}[Uniform mixing within phases]\label{lem:arithmix}
For every compact $C\subset(0,\infty)$,
\[
\sup_{z\in C}\left\|
P_s(z,\cdot)-\pi_{(\log z+s)\bmod h}
\right\|_{\TV}\longrightarrow0.
\]
\end{lemma}
\begin{proof}
By Lemmas~\ref{lem:phasechain} and \ref{lem:phaselaws}, every
skeleton is an irreducible aperiodic countable-state chain with
an invariant probability measure. The countable-state convergence
theorem \cite[Theorem~1.8.3]{norris} gives
$P_{nh}(z,\cdot)\to\pi_\phi$ for $z\in S_\phi$.
The convergence is in total variation, since convergence of all
state probabilities to a probability mass function implies
convergence in $\ell^1$.

To obtain uniformity across initial phases, choose a fixed
reference phase $\phi_0$. For each $z\in C$ let $\delta(z)\in[0,h)$
satisfy $\log z+\delta(z)\equiv\phi_0\pmod h$.
The measures $P_{\delta(z)}(z,\cdot)$ are supported on $S_{\phi_0}$.
By compact containment from Lemma~\ref{lem:feller} they are
uniformly tight over $z\in C$. Each compact subset of the positive
half-line meets $S_{\phi_0}$ in a finite set. Pointwise convergence
of the skeleton is uniform on finite sets, so
\[
\sup_{z\in C}
\left\|P_{\delta(z)}(z,\cdot)P_{nh}-\pi_{\phi_0}\right\|_{\TV}\to0.
\]
For sufficiently large $s$, write
$s=\delta(z)+nh+r$, $0\leq r<h$, with $n\to\infty$ uniformly
in $z\in C$. Contraction of total variation by $P_r$ yields
\[
\|P_s(z,\cdot)-\pi_{\phi_0}P_r\|_{\TV}
\leq\|P_{\delta(z)+nh}(z,\cdot)-\pi_{\phi_0}\|_{\TV}.
\]
Use $\pi_{\phi_0}P_r=\pi_{(\log z+s)\bmod h}$ to finish.
\end{proof}

\section{Statistical phase expansion and the joint gamma limit}\label{sec:proof-statistical}

\begin{definition}[Log-likelihood and statistical remainder]
For $i\geq2$, let $\widehat p_{i,n}=n^{-1}\sum_{j=1}^n Y_{i,j}$,
and define
\[
L_{i,n}=\sum_{j=1}^n
\left[Y_{i,j}\log\frac{p_i}{b}
 +(1-Y_{i,j})\log\frac{1-p_i}{1-b}\right],
\]
\[
Q_{i,t}=N_i(t-1)D(\widehat p_{i,N_i(t-1)}\Vert p_i).
\]
At a zero count set $L_{i,0}=Q_{i,t}=0$; at empirical means zero
or one use the usual continuous extension of relative entropy.
\end{definition}

\begin{lemma}[Statistical phase expansion]\label{lem:phaseexp}
For each suboptimal arm,
\[
\log Z_{i,t}=\ell(t)+c_i
-L_{i,N_i(t-1)}-Q_{i,t}+o(1)\qquad\as
\]
\end{lemma}
\begin{proof}
Put $n=N_i(t-1)$. By Lemmas~\ref{lem:beta} and \ref{lem:ratio},
\[
\log Z_{i,t}=\log t-\tfrac12\log n
 +\log C_i(\widehat p_{i,n},b)-nD(\widehat p_{i,n}\Vert b)+o(1).
\]
The exact likelihood identity is
\[
nD(\widehat p_{i,n}\Vert b)
=L_{i,n}+nD(\widehat p_{i,n}\Vert p_i).
\]
By Lemma~\ref{lem:counts}, $\log n=\log\log t-\log d_i+o(1)$
almost surely. By the strong law,
$C_i(\widehat p_{i,n},b)\to C_i(p_i,b)$.
Since $c_i=\log(C_i(p_i,b)\sqrt{d_i})$, substitution proves
the claimed expansion.
\end{proof}

\begin{lemma}[Joint gamma limit]\label{lem:gamma}
Jointly,
\[
(Q_{2,t},\ldots,Q_{K,t})\Rightarrow(Q_2,\ldots,Q_K),
\]
where $Q_i$ are independent $\Gam(1/2,1)$ random variables.
\end{lemma}
\begin{proof}
Let $m_i(t)=\lfloor\log t/d_i\rfloor$ and
$U_{i,n}=\sum_{j=1}^n(Y_{i,j}-p_i)$. Lemma~\ref{lem:counts}
gives $N_i(t-1)/m_i(t)\to1$ almost surely.
For $\epsilon,\delta>0$ and $m=m_i(t)$, $n=N_i(t-1)$,
\begin{align*}
\Pp(|U_{i,n}-U_{i,m}|>\epsilon\sqrt m)
&\leq\Pp(|n/m-1|>\delta)\\
&\quad+\Pp\left(
\max_{|k-m|\leq\delta m}|U_{i,k}-U_{i,m}|>\epsilon\sqrt m
\right).
\end{align*}
The first probability vanishes. Kolmogorov's maximal inequality
applied to the forward and reversed blocks of independent centered
increments bounds the second by $C_i\delta/\epsilon^2+o(1)$.
Let $\delta\downarrow0$ to obtain
$(U_{i,N_i(t-1)}-U_{i,m_i(t)})/\sqrt{m_i(t)}\to0$
in probability. This random-index argument is the standard
maximal-inequality proof of the random-index CLT
\cite[Theorem~2.5.5 and Exercise~3.4.6]{durrett};
it does not assume independence of the sampling counts and rewards.

At the deterministic indices $m_i(t)$, the ordinary CLT and
independence of the underlying reward sequences give
\[
\left(\frac{U_{i,m_i(t)}}{\sqrt{m_i(t)p_i(1-p_i)}}\right)_{i=2}^K
\Rightarrow(G_2,\ldots,G_K),
\]
with independent standard normal $G_i$. The preceding
random-index estimate and $N_i(t-1)/m_i(t)\to1$ transfer this joint
limit to the normalized centered sums at the actual counts.
Taylor expansion yields
\[
D(p_i+x\Vert p_i)
=\frac{x^2}{2p_i(1-p_i)}+O(|x|^3).
\]
At the random count $n$, $U_{i,n}/\sqrt n$ is tight, so
$n|\widehat p_{i,n}-p_i|^3=o_{\Pp}(1)$. Consequently
\[
Q_{i,t}=\frac{U_{i,n}^2}{2np_i(1-p_i)}+o_{\Pp}(1).
\]
The continuous mapping theorem gives the joint limit
$(G_i^2/2)_{i=2}^K$, whose components are independent
$\Gam(1/2,1)$ variables.
\end{proof}

\begin{proposition}[Joint limiting phases]\label{prop:phase}
If $t_n\to\infty$ and $\theta_{i,t_n}\to\theta_i$ for all
$i\in J$, then
\[
(\log Z_{i,t_n}\bmod h_i)_{i\in J}
\Rightarrow((\theta_i-Q_i)\bmod h_i)_{i\in J}.
\]
In particular, the limiting phases are independent.
\end{proposition}
\begin{proof}
For $i\in J$, each summand of $L_{i,n}$ is a value of
$-\log M_i$ and hence lies in $h_i\Z$. Reduce the expansion
of Lemma~\ref{lem:phaseexp} modulo $h_i$ and apply
Lemma~\ref{lem:gamma}, using the continuity of the projection
onto the phase circle.
\end{proof}

\section{Joint convergence and classification of vector limits}\label{sec:proof-classification}

\begin{lemma}[Unique joint limit along convergent phases]\label{lem:joint}
Define $\nu_{i,\theta}$ as in
Theorem~\ref{thm:joint-classification}.

If $t_n\to\infty$ and
$\theta_{i,t_n}\to\theta_i$ for each $i\in J$, then
\[
    \mathbf{Z}_{t_n}
    \Rightarrow
    \bigotimes_{i=2}^{K}\nu_{i,\theta_i}.
\]
\end{lemma}
\begin{proof}
By Lemma~\ref{lem:tight}, it suffices to identify an arbitrary
subsequential limit $\mu$ of the vector along the given sequence.
Relabel the subsequence so that $\ZZ_{t_n}\Rightarrow\mu$.
For fixed $H>0$ set $T_n=\lfloor t_ne^{-H}\rfloor$.
By tightness extract a further subsequence (which may depend on $H$)
on which $\ZZ_{T_n}\Rightarrow\mu_H$.
Since $\log(t_n/T_n)\to H$, Lemma~\ref{lem:local}, applied on a
window slightly longer than $H$, and stochastic continuity yield
\begin{equation}\label{eq:backward}
\mu=\mu_H P_H.
\end{equation}
Since $\ell(T_n)=\ell(t_n)-H+o(1)$, the phase projection of
$\mu_H$ is, by Proposition~\ref{prop:phase},
\begin{equation}\label{eq:backwardphases}
\bigotimes_{i\in J}\Law((\theta_i-H-Q_i)\bmod h_i).
\end{equation}
This statement does not require that $\mu_H$ itself be a product
measure.

Conditional on a deterministic initial vector $z$,
$P_H(z,\cdot)=\bigotimes_{i=2}^K P_H^{(i)}(z_i,\cdot)$.
For nonarithmetic coordinates use Lemma~\ref{lem:nonarith};
for arithmetic ones use Lemma~\ref{lem:arithmix}. These results
hold uniformly over compact sets of initial values. In particular,
for any bounded Lipschitz $f$ on the positive orthant, the difference
between $P_H f(z)$ and its integral against
\[
\left(\bigotimes_{i\notin J,\ i\geq2}\pi_i\right)
\otimes
\left(\bigotimes_{i\in J}\pi_{i,(\log z_i+H)\bmod h_i}\right)
\]
(with coordinates in their original order) vanishes uniformly on
compacts as $H\to\infty$. To see the product estimate, telescope
the replacement of coordinate measures one at a time and observe
that integrating out the other coordinates preserves the bound and
Lipschitz constant of $f$ as a function of the remaining coordinate.

The family of possible $\mu_H$ is uniformly tight: each is a
subsequential weak limit of the same tight family of vector laws;
a common compact carries the same lower probability bound in all
limits by the closed-set part of the Portmanteau theorem.
Thus the uniform-on-compact estimates can be integrated against
$\mu_H$ with an error tending to zero as $H\to\infty$.
By \eqref{eq:backwardphases}, the output phases $(\log z_i+H)\bmod h_i$
under this integral are independent with laws
$\Law((\theta_i-Q_i)\bmod h_i)$. The product of phase kernels
therefore integrates to $\bigotimes_{i=2}^K\nu_{i,\theta_i}$,
independently of $H$. From \eqref{eq:backward} and the vanishing
error we conclude
\[
\mu(f)=\int f\,d\left(\bigotimes_{i=2}^K\nu_{i,\theta_i}\right).
\]
Bounded Lipschitz functions determine the law, so every possible
limit has the asserted form.
\end{proof}

\begin{lemma}[Accessible deterministic phases]\label{lem:torus}
The set of limit points of $(\theta_{i,t})_{i\in J}$ is exactly
$\mathcal T$. For $J\ne\varnothing$, $\mathcal T$ is a translate
of a connected subtorus of dimension
$\operatorname{rank}_{\mathbb Q}\{h_i^{-1}:i\in J\}$.
\end{lemma}
\begin{proof}
The sequence $\ell(t)$ is eventually increasing to infinity and
$\ell(t+1)-\ell(t)\to0$. In the compact product group of phase circles,
the positive-time tail closure of the one-parameter subgroup
$s\mapsto(s\bmod h_i)_{i\in J}$ equals its full closure.
Indeed, compactness gives arbitrarily large positive returning times
arbitrarily close to the identity, by subtracting sufficiently
separated terms of a convergent subsequence of the group elements
at integer times. Adding these positive returning times to any fixed
real time approximates its group element by unbounded positive times.
A diagonal argument does the same for points of the full closure.
The vanishing mesh of $\ell(t)$ then permits approximation by
integer observation times, proving the claim about limit points.
The closure of a connected subgroup is connected; normalizing the
circles to $\R/\Z$ gives the torus flow with frequency vector
$(h_i^{-1})_{i\in J}$. By the character form of Kronecker's
theorem \cite{kronecker}, the annihilator is the lattice of integer
relations among the frequencies. Its rank is
$|J|-\operatorname{rank}_{\mathbb Q}\{h_i^{-1}:i\in J\}$,
which gives the stated dimension.
\end{proof}

\begin{lemma}[Distinct phase marginals]\label{lem:distinct}
For arithmetic $i$, the map $\theta\mapsto\nu_{i,\theta}$ is weakly
continuous and injective on $\R/h_i\Z$.
\end{lemma}
\begin{proof}
Weak continuity follows from Lemma~\ref{lem:phaselaws} and
bounded convergence in the gamma mixture. If $X\sim\nu_{i,\theta}$,
then $\log X\bmod h_i$ has law $(\theta-Q_i)\bmod h_i$.
Hence
\[
\int e^{2\pi \mathrm{i}\log z/h_i}\,\nu_{i,\theta}(dz)
=e^{2\pi \mathrm{i}\theta/h_i}(1+2\pi \mathrm{i}/h_i)^{-1/2},
\]
where $\mathrm{i}^2=-1$. The gamma characteristic function
factor is nonzero, so distinct phases on the circle give distinct laws.
\end{proof}

\begin{proposition}[Vector classification]\label{prop:classification}
The set of all subsequential limits of $\ZZ_t$ is precisely
\[
\left\{\bigotimes_{i=2}^K\nu_{i,\theta_i}:
\theta\in\mathcal T\right\}.
\]
The parametrization is continuous and injective. In particular,
$\ZZ_t$ converges in distribution exactly when $J=\varnothing$,
in which case its limit is $\bigotimes_{i=2}^K\pi_i$.
\end{proposition}
\begin{proof}
Every point in $\mathcal T$ is attainable along a subsequence by
Lemma~\ref{lem:torus}, and Lemma~\ref{lem:joint} gives its limiting
law. Conversely every subsequential limit admits a further
subsequence with convergent phases by compactness, so is of this
form. By Lemma~\ref{lem:distinct}, the law depends continuously
on the phase vector and is injectively parametrized by it, since
the marginals identify each arithmetic phase. The projection of
$\mathcal T$ onto any individual arithmetic circle is surjective.
Hence if $J$ is nonempty there is more than one vector limit.
If $J$ is empty the product measure is the unique possible limit,
and tightness gives convergence.
\end{proof}

\section{Noncancellation of phases and convergence of weighted sums}\label{sec:proof-sums}

\begin{lemma}[Wrapped gamma density]\label{lem:wrapped}
For $Q\sim\Gam(1/2,1)$, the density of $Q\bmod h$ with respect
to normalized Lebesgue measure on the circle of length $h$ is
\[
g_h(x)=\frac h{\sqrt\pi}\sum_{k=0}^\infty
\frac{e^{-(x+kh)}}{\sqrt{x+kh}},\qquad 0<x<h,
\]
extended periodically. It satisfies
\[
\frac1h\int_0^h g_h(x)\,dx=1,\qquad
\inf_{0<x<h}g_h(x)>0,\qquad
g_h(x)\sim\frac{h}{\sqrt{\pi x}}\quad(x\downarrow0).
\]
For an arithmetic coordinate,
\[
\nu_\theta(dz)=g_h((\theta-\log z)\bmod h)\,\pi(dz).
\]
\end{lemma}
\begin{proof}
Sum the gamma density $e^{-q}/\sqrt{\pi q}$ over all nonnegative
translates by $kh$ and multiply by $h$ to account for normalization
of the uniform measure. This gives the formula and normalization.
The term with $k=1$ has a positive lower bound on $(0,h)$.
The term with $k=0$ supplies the singularity at zero, while the
remaining terms are uniformly bounded there. Integrating the
phase kernel $\pi_\phi$ against the law of $(\theta-Q)\bmod h$,
and comparing with the uniform disintegration of $\pi$ in
Lemma~\ref{lem:phaselaws}, gives the Radon--Nikodym formula.
The value assigned to $g_h$ at zero has no effect: the phase
projection of $\pi$ is nonatomic.
\end{proof}

\begin{lemma}[Negative moments]\label{lem:negmom}
Each invariant coordinate law has finite negative moments of all
integer orders:
\[
\int z^{-k}\pi_i(dz)<\infty,\qquad k\in\N.
\]
\end{lemma}
\begin{proof}
Suppress the index. By Lemma~\ref{lem:invariant},
$\int z^{-k}\pi(dz)=d^{-1}\E W^{-k-1}$.
Let $a_-=\min\operatorname{supp} M\in(0,1)$. For any integer $N$,
\[
W\geq\sum_{j=0}^N E_ja_-^j\geq a_-^N\sum_{j=0}^NE_j.
\]
The last sum has law $\Gam(N+1,1)$, whose negative moment
of order $k+1$ is finite for $N>k$. This proves the result.
\end{proof}

\begin{lemma}[Relative concentration under exponential tilting]
\label{lem:tilt}
Let $X>0$ be a random variable with $\E X^{-k}<\infty$ for all
$k\in\N$. For $u>0$ let
\[
\Pp_u(dx)=\frac{e^{-ux}\Pp(X\in dx)}{\E e^{-uX}}.
\]
There exists a sequence $u_n\to\infty$ such that
\[
\frac{\Var_{u_n}(X)}{(\E_{u_n}X)^2}\longrightarrow0.
\]
\end{lemma}
\begin{proof}
Put $\psi(u)=\E e^{-uX}$, $m(u)=-\frac{d}{du}\log\psi(u)=\E_u X$,
and $w(u)=um(u)$. These are smooth for $u>0$ because the
exponential factor controls all positive powers of $X$.
For every integer $k\geq1$,
$\psi(u)\leq C_k u^{-k}\E X^{-k}$ by $e^{-v}\leq C_kv^{-k}$.
Thus $\psi$ decays faster than every fixed negative power.
If $w$ were bounded for all sufficiently large $u$, then
$m(u)\leq C/u$, and integrating the logarithmic derivative
would give $\psi(u)\geq c u^{-C}$, a contradiction.
Consequently $w$ is unbounded at infinity.
Differentiating,
\[
m'(u)=-\Var_u(X),\qquad w'(u)=m(u)-u\Var_u(X).
\]
For integers $n$ larger than $w(u_0)$, choose $u_n$ to be the
first point after some fixed $u_0>0$ at which $w$ reaches $n$.
Then $u_n\to\infty$, $w(u_n)=n$, and $w'(u_n)\geq0$.
Hence
\[
\frac{\Var_{u_n}(X)}{m(u_n)^2}
\leq\frac1{u_nm(u_n)}=\frac1n.
\]
\end{proof}

\begin{lemma}[Unbounded amplification of the phase effect]\label{lem:amp}
For an arithmetic coordinate define the positive functions
\[
\Psi(u)=\int e^{-uz}\pi(dz),\qquad
F(u,\theta)=\frac{\int e^{-uz}\nu_\theta(dz)}{\Psi(u)},\quad u>0.
\]
For each $u$, $F$ is continuous and periodic in $\theta$ with
period $h$, and its phase mean is one. There is $c_h>0$ with
$F(u,\theta)\geq c_h$ for all $u,\theta$. Furthermore, along
some sequence $u_n\to\infty$,
\[
\sup_\theta F(u_n,\theta)\longrightarrow\infty.
\]
\end{lemma}
\begin{proof}
Continuity follows from Lemma~\ref{lem:distinct}.
The phase mean and uniform lower bound follow from
Lemma~\ref{lem:wrapped}. Let $\pi^{(u)}$ be the probability
measure $e^{-uz}\pi(dz)/\Psi(u)$, so that
\[
F(u,\theta)=\E_{\pi^{(u)}}[g_h((\theta-\log X)\bmod h)].
\]
By Lemmas~\ref{lem:negmom} and \ref{lem:tilt}, there are
$u_n\to\infty$ and $m_n=\E_{\pi^{(u_n)}}X>0$ with
$\Var_{\pi^{(u_n)}}(X)/m_n^2\leq1/n$.
Put $\delta_n=n^{-1/4}$. By Chebyshev's inequality,
\[
\pi^{(u_n)}\left(\left|X/m_n-1\right|>\delta_n/2\right)
\leq4/(n\delta_n^2)\longrightarrow0.
\]
Thus $\pi^{(u_n)}(|\log X-\log m_n|\leq\delta_n)\to1$.
Choose $\theta_n=(\log m_n+2\delta_n)\bmod h$. On this
high-probability event, the argument of $g_h$ is in
$[\delta_n,3\delta_n]$ for sufficiently large $n$. By the singularity
in Lemma~\ref{lem:wrapped}, there is $c>0$ such that
\[
F(u_n,\theta_n)\geq
\frac{c}{\sqrt{3\delta_n}}\,
\pi^{(u_n)}(|\log X-\log m_n|\leq\delta_n)\to\infty.
\]
\end{proof}

\begin{lemma}[Noncancellation of phase factors]\label{lem:nocancel}
Let $I$ be a nonempty finite set of arithmetic coordinates.
For any phases $\theta_i$ and positive constants $w_i$, there is
a fixed $u>0$ for which
\[
H_u(s)=\prod_{i\in I}F_i(w_i u,\theta_i+s)
\]
is nonconstant as a function of $s\in\R$.
\end{lemma}
\begin{proof}
Write $m=|I|$. For fixed $u$, each positive periodic factor has
period mean one; its time average on $[0,T]$ tends to one as
$T\to\infty$, regardless of the relationships between the periods.
The upper asymptotic proportion of times on $[0,T]$ where an
individual factor exceeds $2m$ is at most $1/(2m)$, by Markov's
inequality for Lebesgue measure. The union of these $m$ exceptional
sets has upper asymptotic proportion at most $1/2$.
There consequently exist times at which every factor is at most
$2m$, so
\[
\inf_s H_u(s)\leq(2m)^m,\qquad u>0.
\]
Fix one $j\in I$. By Lemma~\ref{lem:amp} and $w_j>0$,
there exist $u_n\to\infty$ with
$\sup_\phi F_j(w_j u_n,\phi)\to\infty$.
Changing $s$ realizes every phase of this factor, and all remaining
factors have positive lower bounds $c_i$ independent of $u_n,s$.
Thus
\[
\sup_s H_{u_n}(s)
\geq\left(\prod_{i\in I\setminus\{j\}}c_i\right)
\sup_\phi F_j(w_j u_n,\phi)\longrightarrow\infty.
\]
Choose a single finite $u=u_n$ for which this supremum exceeds
$(2m)^m$. Then $H_u$ is nonconstant. No commensurability
assumption was used.
\end{proof}

\begin{proposition}[Weighted sums and the total conditional error]
\label{prop:sum}
For fixed $w_i\geq0$, not all zero, the random variable
$\sum_{i=2}^K w_i Z_{i,t}$ converges in distribution if and only if
$\{i\in J:w_i>0\}=\varnothing$. In that case its limit has the law
of $\sum_{i:w_i>0}w_iZ_{i,\infty}$ with independent
$Z_{i,\infty}\sim\pi_i$.
If $\{i\in J:w_i>0\}\ne\varnothing$, the weighted sum has continuum
many subsequential limiting laws.
\end{proposition}
\begin{proof}
By Proposition~\ref{prop:classification} and continuity of the
weighted sum, the full set of its subsequential limits is the family
of laws of weighted sums of independent variables with coordinate
laws $\nu_{i,\theta_i}$, $\theta\in\mathcal T$. Indeed, each such
vector limit gives a scalar limit, and every subsequential scalar
limit can be refined to a convergent vector subsequence by tightness.
Write $\lambda_\theta^{(w)}$ for the corresponding scalar law.
If no positive-weight arm is arithmetic, all these laws coincide,
giving convergence by tightness.

Otherwise put $I=\{i\in J:w_i>0\}$ and choose one $\theta^0\in\mathcal T$.
For any $s\in\R$, the joint phase obtained by adding $s$ to every
arithmetic coordinate belongs to $\mathcal T$.
Using independence in the subsequential vector limits, the Laplace
transform of the weighted sum is
\[
\int e^{-ux}\lambda_{\theta^0+s}^{(w)}(dx)
=\left(\prod_{i:w_i>0}\Psi_i(w_i u)\right)
\prod_{i\in I}F_i(w_i u,\theta_i^0+s),
\]
where $\Psi_i(v)=\int e^{-vz}\pi_i(dz)$ also for nonarithmetic $i$.
Lemma~\ref{lem:nocancel} gives a fixed finite $u>0$ for which the
right-hand side is nonconstant in $s$. The prefactor is strictly
positive and independent of $s$. Therefore at least two accessible
phases yield different limiting probability measures. This shows
failure of convergence; importantly, $u$ has been fixed before any
subsequential limit of the original random variables is taken.
The function of $s$ displayed above is also continuous. Its image
contains a nondegenerate interval, so the family has at least
continuum many distinct laws. Probability measures on the positive
half-line are determined by their distribution functions on a
countable dense set, so there can be no more than continuum many.
\end{proof}

\section{Proofs of the main theorems}

\begin{proof}[Proof of Theorem~\ref{thm:process-limit}]
Part~(1) follows from Lemmas~2 and~6.

Part~(2) is established in Lemma~10.

The nonexplosion of the limiting PDMP is proved
in Lemma~12. The functional convergence in
logarithmic time follows from Lemma~13.
Together, these results establish Part~(3).
\end{proof}

\begin{proof}[Proof of Theorem~\ref{thm:invariant-laws}]
The almost sure convergence of the perpetuity,
the identity
\[
    \mathbb{E}[W_i^{-1}]=d_i,
\]
and the representation of the invariant probability
measure $\pi_i$ are established in Lemma~15,
using the Lamperti representation of Lemma~14.
This proves Part~(1).

Part~(2) follows from Lemma~16.

The existence, weak continuity, support properties,
and covariance of the arithmetic phase measures
are established in Lemma~18, using the phase
rotation and irreducibility properties of Lemma~17.

The uniform convergence in total variation within
arithmetic phases follows from Lemma~19.
This proves Part~(3).
\end{proof}

\begin{proof}[Proof of Theorem~\ref{thm:joint-classification}]
The statistical phase expansion of Lemma~20 and
the joint gamma limit of Lemma~21 yield the joint
limiting phase distribution in Proposition~2.

Combining this result with the logarithmic-window
process limit and the mixing properties of the
limiting PDMP, the backward-window argument of
Lemma~22 establishes
\[
    \mathbf{Z}_{t_n}
    \Rightarrow
    \bigotimes_{i=2}^{K}\nu_{i,\theta_i}
\]
along every sequence with convergent deterministic
phases. This proves Part~(1).

Lemma~23 identifies the set of accessible
deterministic phases and establishes the dimension
formula for $\mathcal{T}$.

Lemma~24 establishes the weak continuity and
injectivity of the arithmetic marginal
parametrizations.

Combining these results, Proposition~3 identifies
the full set of subsequential limiting distributions
of $\mathbf{Z}_t$ and proves that its parametrization
by $\mathcal{T}$ is continuous and injective.
This establishes Part~(2).

Finally, Proposition~3 also establishes that
$\mathbf{Z}_t$ converges in distribution if and only
if $J=\varnothing$, in which case its limiting
distribution is
\[
    \bigotimes_{i=2}^{K}\pi_i.
\]
This proves Part~(3).
\end{proof}

\begin{proof}[Proof of Theorem~\ref{thm:weighted-sums}]
By Theorem~\ref{thm:joint-classification} and
continuity of the weighted-sum map, the
subsequential limiting distributions of
\[
    S_t^{(w)}=\sum_{i=2}^{K}w_iZ_{i,t}
\]
are precisely the distributions of the corresponding
weighted sums of independent random variables
with coordinate laws $\nu_{i,\theta_i}$,
where $\boldsymbol{\theta}\in\mathcal{T}$.

Lemmas~25--28 establish the properties of the
phase-dependent Laplace transform factors needed
for the noncancellation argument of Lemma~29.

Proposition~4 then establishes the necessary and
sufficient condition for convergence in distribution
of $S_t^{(w)}$, identifies its limiting distribution
when convergence holds, and proves the existence
of continuum many distinct subsequential limiting
distributions otherwise.

This proves Part~(1).

Taking $w_i=1$ for every $i\geq 2$ and using
\[
    Z_t=t(1-q_t)=\sum_{i=2}^{K}Z_{i,t},
\]
we obtain Part~(2).

Finally, since
\[
    tR_t=\sum_{i=2}^{K}(b-p_i)Z_{i,t}
\]
and $b-p_i>0$ for every $i\geq 2$, Part~(3)
follows by taking $w_i=b-p_i$ in Part~(1).
\end{proof}

\section{Moments, prior dependence and scope of convergence}\label{sec:further-results}

\begin{proposition}[Moments and prior dependence]\label{prop:moments}
For every invariant coordinate law $\pi_i$,
\[
\int z\,\pi_i(dz)=\frac1{d_i},\qquad
\int z^2\,\pi_i(dz)=\infty.
\]
If $J=\varnothing$, the limiting total error $Z_\infty$ has
finite mean $\sum_{i=2}^K d_i^{-1}$ and infinite variance.
The limiting normalized conditional pseudo-regret has mean
$\sum_{i=2}^K(b-p_i)/d_i$ and infinite variance.
In the nonarithmetic case these limiting laws are independent of
the prior parameters. In the arithmetic case the phase
parametrization depends on the priors through
$\alpha_i\log a_{i,+}+\beta_i\log a_{i,-}$ in $c_i$,
which can also shift the joint phase subtorus when the periods
are rationally related.
\end{proposition}
\begin{proof}
Extend Lemma~\ref{lem:invariant} to nonnegative functions
by monotone convergence. Thus
\[
\int z\,\pi_i(dz)=d_i^{-1},\qquad
\int z^2\,\pi_i(dz)=d_i^{-1}\E W_i.
\]
Tonelli's theorem and $\E M_i=1$ give
\[
\E W_i=\sum_{n=0}^\infty \E E_{i,n}
\prod_{j=1}^n \E M_{i,j}=\sum_{n=0}^\infty1=\infty.
\]
The sums in question are positive weighted sums with finite
means; a summand with infinite second moment and positive weight
forces an infinite second moment of the sum. In the nonarithmetic
case the perpetuity and invariant measure are functions only of
the true Bernoulli parameters. In the arithmetic case the prior
dependence follows from the explicit $c_i$ and the definition of
$\mathcal T$.
\end{proof}

\begin{proposition}[Scope of the distributional conclusion]
In the fully nonarithmetic case, the expectation of the limiting
law of $t(1-q_t)$ is finite, but convergence in distribution alone
does not imply convergence of the expectations. In particular,
the assertion $t\E(1-q_t)\to\sum_{i=2}^K d_i^{-1}$ is not part
of our results.
\end{proposition}
\begin{proof}
The limiting expectation is given by Proposition~\ref{prop:moments}.
Passing from the weak limit to the expectation of an unbounded
function requires further control, for instance uniform
integrability of the original normalized errors. The localized
Lyapunov estimates used here prove tightness rather than such
uniform integrability. No convergence of expectations is asserted.
\end{proof}

\section{Further research directions}

The results of the present paper suggest several directions
for further investigation.

First, it would be natural to study the precise tail
asymptotics of the limiting distributions.
The perpetuity representation of the invariant measures
suggests that the Kesten--Goldie theory may provide
explicit power-law asymptotics in the nonarithmetic case
and logarithmically periodic corrections in the
arithmetic case.
A related problem is to determine the dependence of
the moments of the arithmetic limiting distributions
on their phase parameters.

Second, the convergence in distribution established
in this paper raises the question of convergence of
moments.
In particular, uniform integrability of the normalized
conditional selection probabilities would provide a
direct connection between the distributional limit
theorems and the classical asymptotic results on
expected regret.
It would also be interesting to obtain quantitative
rates of convergence, both to the invariant measures
in the nonarithmetic case and to the phase-dependent
limiting distributions in the arithmetic case.

Third, the arithmetic oscillations motivate the study
of logarithmically averaged distributions.
One may ask whether the measures
\[
    \frac{1}{\log T}
    \sum_{t=1}^{T}\frac{1}{t}
    \operatorname{Law}(\mathbf{Z}_t)
\]
converge weakly as $T\to\infty$, even when ordinary
distributional convergence fails.
The structure of the accessible phase torus suggests
that the limiting measure should be obtained by
averaging the phase-dependent product measures with
respect to the normalized Haar measure on that torus,
under its natural identification with a translate of
a compact subgroup.

Fourth, the noncancellation result for nonnegative
weighted sums raises the corresponding question for
signed linear combinations and more general functions
of the normalized conditional selection probabilities.
A characterization of the functions for which arithmetic
oscillations disappear would provide a more complete
description of the observable consequences of the
arithmetic structure.

Fifth, it would be natural to extend the present
framework beyond the Beta--Bernoulli model.
For a parametric reward family with densities $f_p$
and $f_b$, the natural candidate for the limiting
jump multiplier is the likelihood ratio
\[
    M=\frac{f_b(X)}{f_p(X)},
    \qquad X\sim f_p.
\]
Under suitable absolute continuity and integrability
conditions, one has
\[
    \mathbb{E}_p[M]=1,
    \qquad
    \mathbb{E}_p[\log M]=-D(p\Vert b).
\]
These identities suggest that analogous limiting
piecewise deterministic Markov processes may arise
for Thompson sampling in more general parametric
bandit models, particularly in regular
one-parameter exponential families.

Finally, the assumption of a unique optimal arm
deserves further investigation.
When several arms have the same maximal expected
reward, their competing posterior fluctuations may
produce additional dependence in the limiting dynamics.
Understanding this regime, as well as identifying
analogous limit laws for other randomized bandit
algorithms, would clarify the extent to which the
phenomena established in this paper are specific
to Thompson sampling.

\bibliographystyle{splncs04}
\bibliography{mybibliography}

\end{document}